\documentclass{amsart}

\usepackage{amssymb}
\usepackage[expansion=false]{microtype}

\usepackage{tikz-cd}

\usepackage{float}
\usepackage{graphicx}
\usepackage{xcolor}
\usepackage{accents}

\usepackage[bookmarksnumbered, bookmarksopen, 
colorlinks,citecolor=blue,linkcolor=blue,pagebackref]{hyperref}

\newtheorem{mainthm}{Theorem}

\newtheorem{theorem}{Theorem}[section]
\newtheorem{proposition}[theorem]{Proposition}
\newtheorem{lemma}[theorem]{Lemma}
\newtheorem{corollary}[theorem]{Corollary}

\theoremstyle{definition}

\newtheorem{remark}[theorem]{Remark}
\newtheorem{example}[theorem]{Example}

\newcommand{\Q}{\mathbb Q}

\makeatletter
\@ifundefined{subjclassname@2020}{\@namedef{subjclassname@2020}{2020 Mathematics Subject Classification}}{}
\makeatother
\newcommand{\lii}{\log\operatorname{index}}
\newcommand{\VP}{Vigu\'e-Poirrier}
\hypersetup{pdfauthor={Yanning Guo, Ruizhi Huang, Jiale Liu, Yong Liu},
pdftitle={Exponential growth in the homology of free loop spaces}}

\begin{document}

\title[Exponential growth in the homology of free loop spaces]
{Exponential growth in the homology\\of free loop spaces}

\author{Yanning Guo}
\address{Institute of Mathematics, Academy of Mathematics and Systems Science, Chinese Academy of Sciences, Beijing 100190, China}
\email{guoyanning@amss.ac.cn}

\author{Ruizhi Huang} 
\address{State Key Laboratory of Mathematical Sciences \& Institute of Mathematics, Academy of Mathematics and Systems Science, Chinese Academy of Sciences, Beijing 100190, China
	\newline
	\indent School of Mathematical Sciences, University of Chinese Academy of Sciences, Beijing 100049, China} 
\email{huangrz@amss.ac.cn} 
   \urladdr{https://sites.google.com/site/hrzsea/}

\author{Jiale Liu}
\address{Institute of Mathematics, Academy of Mathematics and Systems Science, Chinese Academy of Sciences, Beijing 100190, China}
\email{liujiale@amss.ac.cn}

\author{Yong Liu}
\address{Institute of Mathematics, Academy of Mathematics and Systems Science, Chinese Academy of Sciences, Beijing 100190, China}
\email{liuyong24@amss.ac.cn}

\date{}


\begin{abstract}
For a simply connected CW complex with rational homology of finite
type, the cumulative rational Betti numbers of the free and based loop
spaces agree up to a subexponential factor if either sequence grows
at most exponentially.
In particular, we prove \VP{}'s conjecture.
We also characterize good exponential growth in the sense of
F\'elix, Halperin and Thomas.
\end{abstract}

\maketitle
\setcounter{tocdepth}{1}
\tableofcontents

\section{Introduction}

We take coefficients in $\Q$. A graded vector space $U$ is of \emph{finite type}
if $\dim U_j<\infty$ for every $j$. For a space $Y$ with rational
homology of finite type, let
\[
 B_Y(N)=\sum_{j=0}^N\dim H_j(Y).
\]
Following \VP{} \cite[p.~414]{VP}, we say that the Betti numbers
of $Y$ \emph{grow exponentially} if there are constants
$1<C_1<C_2<\infty$ such that
\[
 C_1^N\le B_Y(N)\le C_2^N
\]
for all sufficiently large integers $N$.

Let $X$ be a simply connected space of CW homotopy type with
rational homology of finite type. Write $LX=\operatorname{Map}(S^1,X)$
and $\Omega X$ for the free and based loop spaces of $X$.
In 1984 \VP{} \cite[p.~415]{VP} conjectured that the Betti numbers
of $LX$ grow exponentially if and only if the Betti numbers of
$\Omega X$ do. We prove the conjecture by comparing $B_{LX}(N)$ and
$B_{\Omega X}(N)$ at the same $N$.

\begin{mainthm}\label{thm:A}
Let $X$ be a simply connected space of CW homotopy type with rational
homology of finite type. If
\[
 \limsup_{N\to\infty}\frac{\log B_Y(N)}N<\infty
 \quad\text{for either }Y=LX\text{ or }Y=\Omega X,
\]
then
\begin{equation}\label{eq:main}
 \log B_{LX}(N)=\log B_{\Omega X}(N)+o(N).
\end{equation}
In particular, the Betti numbers of $LX$ grow exponentially if and
only if the Betti numbers of $\Omega X$ grow exponentially.
\end{mainthm}

By \eqref{eq:main}, $N^{-1}\log B_{LX}(N)$ and $N^{-1}\log B_{\Omega X}(N)$
have the same lower and upper limits along every subsequence.
In Example~\ref{ex:osc} we realize any prescribed pair of lower
and upper limits $0<\rho<\alpha<\infty$.

We next consider the case of a common positive finite limit.
Following F\'elix, Halperin and Thomas \cite[pp.~168--169]{FHT13},
we define the \emph{log index} of a graded vector space
$U=\bigoplus_{n\ge0}U_n$ of finite type by
\[
 \lii U=\limsup_{n\to\infty}\frac{\log\dim U_n}{n},
 \quad \log 0=-\infty.
\]
All logarithms are natural. We say that $U$ has
\emph{controlled exponential growth} if $0<\lii U<\infty$ and for
each $\lambda>1$ there is a sequence of positive integers
$n_1<n_2<\cdots$ such that
\[
 n_{i+1}<\lambda n_i,\quad
 \lim_{i\to\infty}\frac{\log\dim U_{n_i}}{n_i}=\lii U.
\]
The free loop space $LX$ has \emph{good exponential growth} if
$H_*(LX)$ has controlled exponential growth and
$\lii H_*(LX)=\lii H_*(\Omega X)$.

We can recover the common limit from certain eigenspaces in
$H^*(LX)$. For each integer $r\ge2$ consider the power map
\[
 \varphi_r\colon LX\longrightarrow LX,\quad
 \varphi_r(\omega)(\zeta)=\omega(\zeta^r),\quad \zeta\in S^1.
\]
On cohomology $\varphi_r^*$ gives the decomposition
\[
 H^j(LX)=\bigoplus_{p\ge0}H^j_{(p)}(LX),\quad
 H^j_{(p)}(LX)=\{x\in H^j(LX)\mid \varphi_r^*x=r^p x\}.
\]
The eigenspaces are independent of $r$ \cite[\S 3]{KY}.
For $m\ge0$ let
\[
 B_{LX}(N,m)=\sum_{j=0}^N\sum_{p=0}^{\lfloor m\rfloor}\dim H^j_{(p)}(LX).
\]

\begin{mainthm}\label{thm:B}
Let $X$ be a simply connected space of CW homotopy type with
rational homology of finite type. The free loop space $LX$ has
good exponential growth if and only if
\begin{equation}\label{eq:based}
 0<\alpha=\lim_{N\to\infty}\frac{\log B_{\Omega X}(N)}{N}<\infty .
\end{equation}
Under \eqref{eq:based}, for every $\eta>0$,
\begin{equation}\label{eq:power}
 \lim_{N\to\infty}\frac{1}{N}\log
 B_{LX}\left(N,\frac{\eta N}{\log N}\right)
 =\lim_{N\to\infty}\frac{\log B_{LX}(N)}{N}=\alpha.
\end{equation}
\end{mainthm}

Theorem~\ref{thm:A} and Lemma~\ref{lem:controlled} give the
equivalence. For \eqref{eq:power} we also use
Proposition~\ref{prop:positive}. We do not know whether a fixed bound
on $p$ suffices in general.

\subsection*{Finite complexes and closed geodesics}
Recall that a simply connected finite CW complex $X$ is
\emph{rationally hyperbolic} if $\dim(\pi_*(X)\otimes\Q)=\infty$
and \emph{rationally elliptic} otherwise. For rationally hyperbolic
finite complexes, F\'elix, Halperin and Thomas
\cite[\S 39, Question~11]{FHTbook} asked whether the Betti numbers
of $LX$ grow exponentially. Their estimates on the ranks of
homotopy groups \cite[Theorem~1]{FHT09} imply \eqref{eq:based},
so Theorem~\ref{thm:B} gives the following answer.

\begin{corollary}\label{cor:finite}
Let $X$ be a simply connected rationally hyperbolic finite CW complex.
Then $LX$ has good exponential growth and \eqref{eq:power} holds with
\[
 \alpha=\lii H_*(\Omega X)=\lii(\pi_*(X)\otimes\Q).
\]
\end{corollary}

The original motivation comes from the closed geodesic problem.
Let $M$ be a simply connected closed manifold of dimension at least
two. By Gromoll and Meyer \cite[Theorem~4]{GM}, unbounded Betti
numbers of $LM$ imply infinitely many geometrically distinct closed
geodesics for every Riemannian metric on $M$. \VP{} and Sullivan
\cite[p.~637]{VS} proved unboundedness when $H^*(M)$ requires at
least two algebra generators.

For a Riemannian metric $g$ on $M$, let $N_g(t)$ denote the
number of geometrically distinct nonconstant closed geodesics of
length at most $t$, counting each image once. The metric $g$ is
\emph{bumpy} if the only periodic Jacobi fields along any nonconstant
closed geodesic, including any iterate, are constant multiples of
the velocity field.

Improving an estimate of Gromov \cite[\S 1.5]{Gr}, Ballmann and
Ziller \cite[p.~629]{BZ} proved that for every bumpy metric $g$
there are constants $K_g,c_g>0$ such that for all sufficiently
large $t$,
\begin{equation}\label{eq:geodesics}
 N_g(t)\ge K_g\max_{0\le j\le c_gt}\dim H_j(LM)
 \ge K_g\frac{B_{LM}(\lfloor c_gt\rfloor)}{\lfloor c_gt\rfloor+1}.
\end{equation}
In the first inequality we decrease $c_g$ if necessary to include
the endpoint. The second follows by averaging. See also
\cite[Theorem~5.33]{FOT} and, for generic metrics,
\cite[Theorem~1.1]{FHT17}.

Ballmann and Ziller use the space of piecewise differentiable
loops with the compact-open topology. The inclusion into $LM$
induces an isomorphism in homology. Indeed, for a compact family
of loops we can choose a common subdivision of $S^1$ so fine that
each arc lies in a convex normal ball. Join successive vertices by
short geodesics. The pointwise geodesic homotopy to the resulting
broken geodesics preserves piecewise differentiability and commutes
with restriction to faces of singular simplices. Applying the
construction to cycles and bounding chains gives surjectivity and
injectivity, respectively.

Thus if $M$ is rationally hyperbolic and $g$ is bumpy,
Corollary~\ref{cor:finite} and \eqref{eq:geodesics} give
\[
 \liminf_{t\to\infty}\frac{\log N_g(t)}{t}
 \ge c_g\lii H_*(\Omega M)>0 .
\]
Indeed, $\lfloor c_gt\rfloor/t\to c_g$ and
$\log(\lfloor c_gt\rfloor+1)/t\to0$.

\subsection*{Previous results and an application to inert maps}
\VP{} \cite[Theorems~4.1--4.3]{VP} proved exponential growth
for finite wedges of at least two simply connected spheres and for
certain closed manifolds. Lambrechts proved exponential growth
for simply connected finite complexes that are coformal and
rationally hyperbolic \cite{LC}, and for connected sums of simply
connected closed manifolds when neither summand is a rational
homology sphere and the rational cohomology algebra of one
summand requires at least two generators \cite{LS}.

For a simply connected wedge of spheres $X$ of finite type,
F\'elix, Halperin and Thomas \cite[Theorem~$1'$]{FHT13} obtained
a more precise estimate for the image of $H_*(\Omega X)\to H_*(LX)$
in a fixed number of consecutive degrees. If
$0<\lii H_*(\Omega X)<\infty$, then for some fixed integer $d$,
\[
 \lim_{n\to\infty}\frac1n\log
 \left(\sum_{j=n}^{n+d}
 \dim\operatorname{im}\big(H_j(\Omega X)\to H_j(LX)\big)\right)
 =\lii H_*(\Omega X).
\]
F\'elix, Halperin and Thomas \cite[Theorems~2 and~3]{FHT13}
also compared free loop spaces by means of fibrations.
For a fibration $F\to Y\to Z$ of simply connected spaces with
rational homology of finite type, the inequality
\begin{equation}\label{eq:gap}
 \lii(\pi_*(Z)\otimes\Q)<\lii(\pi_*(Y)\otimes\Q)
\end{equation}
implies that $LY$ has good exponential growth if and only if $LF$
does. Applications include inert cell attachments and connected sums
under additional hypotheses on the homotopy Lie algebra or the
Hilbert series of the based loop space
\cite[Theorem~4]{FHT13}, \cite[Theorems~1.3 and~1.4]{FHT17}.

Huang and Theriault \cite{HT} considered a homotopy cofibration
of simply connected spaces with rational homology of finite type
\begin{equation}\label{eq:cof}
 \Sigma A\xrightarrow{f}Y\xrightarrow{h}Z.
\end{equation}
The map $f$ is \emph{inert} if $\pi_*(h)\otimes\Q$ is onto, and
\emph{strongly inert} if in addition \eqref{eq:gap} holds.
If $f$ is inert, the homotopy fiber of $h$ is rationally
a wedge of spheres. Applying the fibration theorem to $h$, Huang
and Theriault \cite[Theorem~2.5]{HT} proved that $LY$ has good
exponential growth if $f$ is strongly inert and
$0<\lii H_*(\Omega Y)<\infty$. They also proved that an inert
map $f$ is strongly inert if $A$ is rationally noncontractible,
$\lii H_*(\Omega Y)<\infty$ and the Hilbert series of $H_*(\Omega Z)$
diverges at its radius of convergence \cite[Theorem~4.1]{HT}.

For finite complexes the splitting of $\Omega Y$ in \cite{HT}
already implies that $Y$ is rationally hyperbolic under the
hypotheses below. By Corollary~\ref{cor:finite} we can therefore
omit both \eqref{eq:gap} and the condition on the Hilbert series.
Compare the final remark in \cite[p.~1381]{HT}.

\begin{corollary}\label{cor:cof}
Let \eqref{eq:cof} be a homotopy cofibration of simply connected finite
CW complexes. Suppose that $f$ is inert and that neither $\Sigma A$
nor $Z$ is rationally contractible. Then $LY$ has good exponential
growth and \eqref{eq:power} holds for $Y$ with $\alpha=\lii H_*(\Omega Y)$.
\end{corollary}

\subsection*{Method of proof}
The evaluation fibration $\Omega X\to LX\to X$ has a section
given by the constant loops. Hence $H_*(X)$ is a direct summand
of $H_*(LX)$, but the section does not imply that
$H_*(\Omega X)\to H_*(LX)$ is injective. Let $(\Lambda V,d)$
be the minimal Sullivan model of $X$. To apply
\cite[Proposition~2]{FHT13} directly to the evaluation fibration
we would need
\[
 \lii V<\lii H^*(\Omega X)<\infty .
\]
Yet $\lii V=\lii H^*(\Omega X)$ whenever $0<\lii H^*(\Omega X)<\infty$
\cite[(4)]{FHT13}.

The free loop model has generators $v\in V$ and their shifts
$sv\in sV$, where $|sv|=|v|-1$. In their proof of unboundedness,
\VP{} and Sullivan \cite[pp.~640--643]{VS} passed to a quotient
by closed generators and used powers of two shifted generators.
Halperin and \VP{} \cite[proof of Theorem~III]{HVP} also removed
unshifted generators while retaining their shifts. Goel
\cite[Lemma~3.1]{Goel} used a similar quotient to estimate the
density of large Betti numbers. In each argument the quotient
is fixed. By removing pairs $v,sv$ through a fixed degree,
F\'elix, Halperin and Thomas
\cite[Lemmas~1 and~5, Proposition~3]{FHT13} proved that $LX$ has
good exponential growth if and only if the free loop space of
the corresponding connected cover of $X$ does.

In Section~\ref{sec:model} we introduce two cutoffs $\ell\le k$
that vary with $N$. We first remove the pairs $v,sv$ with $|sv|\le\ell$.
For $\ell<|sv|\le k$ we then remove only $v$. In the resulting
quotient the $sv$ with $\ell<|sv|\le k+1$ are cycles and generate
a free graded commutative subalgebra of the cohomology
(Lemma~\ref{lem:cycles}). We must estimate how much cohomology
we may have gained by removing generators.

For $u>0$ we give degree $j$ weight $e^{-uj}$. After removing
a closed generator of degree $r>1$, the weighted sum of cohomology
dimensions through degree $N$ is at most $(1-e^{-u(r-1)})^{-1}$
times the original sum. For fixed $u$ the factor tends to one as
$r\to\infty$.
Both quotients preserve the grading by the
number $p$ of shifted factors. For the first quotient we compare
sums over $p\le m$. For the second we can compare each $p$ separately
since we remove only unshifted generators (Lemma~\ref{lem:quot}).
We can therefore give each shifted factor an additional weight $z$.
To recover a lower bound for the unweighted sum we apply
H\"older's inequality to finite sums (Lemma~\ref{lem:interp}).

The main difficulty is that a few high degrees may account for
much of the growth of $B_{\Omega X}(N)$ along a subsequence.
For instance, a product of degree at most $N$ can contain at
most one factor of degree greater than $N/2$, regardless of how
many choices there are for the factor. In Section~\ref{sec:est}
we separate the shifted degrees at $n=\lfloor N/\log N\rfloor$.
At most $\log N$ factors can have degree greater than $n$.
For $z=N^\theta$ with $\theta>0$, the extra weight changes the
logarithm of their contribution by at most
$\theta(\log N)^2=o(N)$. For $p$ factors of degree at most $n$, however,
$\log z^p=\theta p\log N$ is of order $N$ when $p$
is of order $N/\log N$.

To obtain the lower bound we first choose factors of degrees
greater than $n$, then fill as much of the remaining degree as
possible with factors of a single degree at most $n$. We pass
from products to cohomology classes in two ways. In
Section~\ref{sec:zero} we take $k=n$ and bound the rank of the
differential on products of shifted generators. In
Section~\ref{sec:positive} we count closed generators by a recurrence
and use convexity to estimate the loss in the exponent.

Together with the upper bounds in Section~\ref{sec:est},
Propositions~\ref{prop:zero} and~\ref{prop:positive} prove
Theorem~\ref{thm:A}. In Section~\ref{sec:rate} we show that
\eqref{eq:based} implies the hypothesis of
Proposition~\ref{prop:positive} and deduce Theorem~\ref{thm:B}.
We prove the corollaries and give examples in Section~\ref{sec:appl}.

\par\vfill
\noindent\begin{minipage}{\linewidth}
\noindent{\bf Acknowledgements.}
Ruizhi Huang was supported in part by the National Natural Science Foundation of China (Grant nos. 12331003 and 12288201) and the National Key R\&D Program of China (No. 2021YFA1002300).

\bigskip
\noindent{\bf Use of artificial intelligence.}
The authors used generative AI tools to assist in developing mathematical results and proofs and in drafting the manuscript. They take full responsibility for its content and final form.
\end{minipage}
\newpage

\section{Two quotients of the free loop model}\label{sec:model}

We identify the eigenspaces of the power maps in the Sullivan
model of $LX$. We then adapt the argument of \VP{} and Sullivan
\cite[Propositions~3 and~4]{VS} to compare weighted sums of
cohomology dimensions under two successive quotients.

\subsection{The power maps}
Let $(\Lambda V,d)$ be the minimal Sullivan model of $X$ over $\Q$.
Here $\Lambda V$ is the free graded commutative algebra on $V$,
and $\Lambda^p V$ is spanned by the monomials of length $p$.
By simple connectivity, minimality and
\cite[Theorem~3.4(2)]{M},
\[
 V=V^{\ge2},\quad dV\subset\Lambda^{\ge2}V,\quad
 \dim V^{x+1}=\dim(\pi_{x+1}(X)\otimes\Q)\quad(x\ge1).
\]
Let $sV$ be a copy of $V$ shifted down one degree. Throughout the
proofs we index the generators by degree in $sV$ and write
\[
 (sV)^x=s(V^{x+1}),\quad a_x=\dim (sV)^x\quad(x\ge1).
\]
The evaluation fibration $\Omega X\to LX\to X$ has Sullivan model
\[
 (\Lambda V,d)\longrightarrow
 C=(\Lambda V\otimes\Lambda sV,D)\longrightarrow(\Lambda sV,0),
\]
where the maps are inclusion and projection and, for $v\in V$,
\begin{equation}\label{eq:diff}
 Dv=dv,\quad D(sv)=-s(dv).
\end{equation}
In \eqref{eq:diff}, $s$ is the derivation of degree $-1$ determined
by $s(v)=sv$ and $s(sv)=0$. The projection kills $V$, so the
differential on $\Lambda sV$ is zero by decomposability of $dv$.
See \cite[p.~637]{VS} for finite complexes and
\cite[Theorem~4.4 and Remark~4.5]{M} for the general case.
Both $C$ and $\Lambda sV$ are finite dimensional in each degree.
By duality,
\[
 B_{LX}(N)=\sum_{j=0}^N\dim H^j(C),\quad
 B_{\Omega X}(N)=\sum_{j=0}^N\dim(\Lambda sV)^j .
\]

For a monomial of $C$, let $p$ be the number of factors in $sV$,
counted with multiplicity. By \eqref{eq:diff}, $D$ preserves $p$.
For the power maps of Section~1 we have
\begin{equation}\label{eq:action}
 H^j_{(p)}(LX)\cong H^j(\Lambda V\otimes\Lambda^p sV,D)
\end{equation}
by \cite[\S 3]{KY}. The decomposition into eigenspaces of
$\varphi_r^*$ is also called the \emph{Hodge decomposition}
\cite[\S 6]{FT}.

Let $(\Lambda\iota,0)$, $|\iota|=1$, be the model of $S^1$
and let $\iota^\vee$ be dual to $\iota$.
Buijs and Murillo \cite[Theorems~1.1 and~3.1]{BM} place the circle
factor on the right. Moving $\iota$ to the left in
$-(v\otimes\iota^\vee)\otimes\iota$ introduces the sign
$(-1)^{|v|-1}$, so we identify $(-1)^{|v|}(v\otimes\iota^\vee)$
with $sv$.
Thus the evaluation $S^1\times LX\to X$ has model
\[
 \Lambda V\longrightarrow\Lambda\iota\otimes C,\quad
 v\longmapsto 1\otimes v+\iota\otimes sv .
\]
Precomposition with the degree $r$ map of $S^1$ replaces $\iota$
by $r\iota$. Hence by adjunction $\varphi_r$ has model $v\mapsto v$,
$sv\mapsto rsv$, which acts by $r^p$ on $\Lambda V\otimes\Lambda^p sV$.

\subsection{Removing generators}
For integers $0\le\ell\le k$ consider the quotients
\[
 C_\ell=C/(V^{\le\ell+1},s(V^{\le\ell+1})),\quad
 E_{\ell,k}=C/(V^{\le k+1},s(V^{\le\ell+1})),
\]
where $V^{\le i}=\bigoplus_{j\le i}V^j$. In particular
$C_0=C$ and $E_{\ell,\ell}=C_\ell$.
Since $V^1=0$ and $dV$ is decomposable,
\[
 d(V^i)\subset\Lambda(V^{<i}),\quad
 D(s(V^i))\subset\Lambda(V^{<i})\otimes s(V^{<i}).
\]
Choose a homogeneous basis of $V$ and the induced basis of $sV$.
To pass from $C$ to $C_\ell$, we kill the pairs $v,sv$ one at
a time in increasing order of $|v|$. To pass from $C_\ell$ to
$E_{\ell,k}$, we kill only $v$, again in increasing order of $|v|$.
At each step the generator we remove is closed. Both ideals are
$D$-stable and homogeneous in $p$. The derivation $s$ descends to
$C_\ell$ but need not descend to $E_{\ell,k}$.

Let $d_\ell$ denote the differential on
$(\Lambda V,d)/(V^{\le\ell+1})$ and let
\[
 Z_\ell(x)=\ker(d_\ell|_{V^{x+1}}),\quad
 z_\ell(x)=\dim Z_\ell(x)\quad (x>\ell).
\]
In $E_{\ell,k}$ we can use both the shifts of closed generators
in $C_\ell$ and the shifts made closed by the second quotient.

\begin{lemma}\label{lem:cycles}
The elements of $sZ_\ell(x)$ for $x>\ell$ and of $s(V^{x+1})$
for $\ell<x\le k+1$ are closed in $E_{\ell,k}$. The subalgebra
generated by the indicated subspaces maps injectively to $H^*(E_{\ell,k})$.
\end{lemma}

\begin{proof}
In $C_\ell$ we have $D(sv)=-s(d_\ell v)$, so $sZ_\ell(x)$
consists of cycles before passing to $E_{\ell,k}$.
For $v\in V^{x+1}$, a nonzero term of $D(sv)$ in $E_{\ell,k}$
must contain an unshifted factor of degree at least $k+2$
and a shifted factor of degree at least $\ell+1$. If $x\le k+1$,
then $|D(sv)|=x+1\le k+2$, which rules out such a term.
The projection
\[
 E_{\ell,k}\longrightarrow(\Lambda s(V^{>\ell+1}),0)
\]
is a chain map by \eqref{eq:diff} and is injective on the subalgebra
generated by the indicated cycles. Hence the subalgebra injects
into cohomology.
\end{proof}

\subsection{Comparing cohomology dimensions}
Let $T$ denote $C$ or any of the intermediate quotients, and
write $T_{(p)}$ for the subcomplex spanned by monomials with $p$
shifted factors. With $N\ge1$ fixed, define
\[
 \begin{aligned}
 F_p(T,u)&=\sum_{j=0}^N e^{-uj}\dim H^j(T_{(p)}),&
 F_{\le m}(T,u)&=\sum_{0\le p\le m}F_p(T,u),\\
 F(T,u;z)&=\sum_{p\ge0} z^pF_p(T,u),&
 F(T,u)&=F(T,u;1)
 \end{aligned}
\]
for $u,m\ge0$ and $z>0$. We take cohomology before truncating
in degree $N$. Since $p\le j$ in degree $j$, all sums are finite.
By \eqref{eq:action},
\[
 F_{\le m}(C,0)=B_{LX}(N,m),\quad F(C,0)=B_{LX}(N).
\]

The following products bound the change in the sums when we
remove generators. For $u>0$ let
\[
 P_k(u)=\prod_{1\le x\le k}(1-e^{-ux})^{-a_x},\quad
 Q_\ell(u)=P_\ell(u)(N+1)^{a_1}
 \prod_{2\le x\le\ell}(1-e^{-u(x-1)})^{-a_x} .
\]
We will also use the elementary bounds
\begin{equation}\label{eq:prod}
 e^{-uk}B_{\Omega X}(k)\le P_k(u),\quad
 \log P_k(u)\le\frac{1}{1-e^{-u}}\sum_{x=1}^k a_x e^{-ux}.
\end{equation}
Indeed, allowing all powers of each generator of $\Lambda sV$,
even in odd degrees, gives the first bound. The second follows
from $-\log(1-y)\le y/(1-y)$ for $0\le y<1$.

\begin{lemma}\label{lem:quot}
For $1\le\ell\le k$, $u>0$, $m\ge0$ and every integer $p\ge0$,
\begin{equation}\label{eq:quot}
 \begin{aligned}
 F_{\le m}(C_\ell,u)&\le Q_\ell(u) F_{\le m}(C,u),\\
 F_p(E_{\ell,k},u)&\le P_k(u)F_p(C_\ell,u).
 \end{aligned}
\end{equation}
\end{lemma}

\begin{proof}
Consider a single step $T\to\bar T=T/(w)$ in which we remove a
generator $w$ of degree $r$. Write $\epsilon=1$ if $w$ is shifted
and $\epsilon=0$ otherwise. Since $w$ is closed in $T$, the exact
sequence $0\to wT\to T\to\bar T\to0$ induces an exact sequence
\[
 H^j(T_{(p)})\longrightarrow H^j(\bar T_{(p)})
       \longrightarrow H^{j+1}((wT)_{(p)}).
\]
Multiplication by $w$ has zero kernel for even $r$ and kernel
$wT$ for odd $r$. Since $D(wy)=(-1)^r wD(y)$, we have
\[
 H^{j+1}((wT)_{(p)})\cong
 \begin{cases}
 H^{j+1-r}(T_{(p-\epsilon)})&\text{if $r$ is even},\\
 H^{j+1-r}(\bar T_{(p-\epsilon)})&\text{if $r$ is odd}.
 \end{cases}
\]
Negative indices give zero. Multiplying the dimension inequality
by $e^{-uj}$ and summing over $0\le j\le N$ gives
\[
 F_p(\bar T,u)\le F_p(T,u)+e^{-u(r-1)}
 \begin{cases}
 F_{p-\epsilon}(T,u)&\text{if $r$ is even},\\
 F_{p-\epsilon}(\bar T,u)&\text{if $r$ is odd},
 \end{cases}
\]
since $j+1-r\le N$.

For $r>1$ let $y=e^{-u(r-1)}<1$. Sum over $0\le p\le m$.
For odd $r$ we use
$\sum_{0\le p\le m}F_{p-\epsilon}(\bar T,u)\le F_{\le m}(\bar T,u)$
and move $yF_{\le m}(\bar T,u)$ to the left. For even $r$ the
corresponding sum for $T$ gives a factor $1+y\le(1-y)^{-1}$.
In both cases
\[
 F_{\le m}(\bar T,u)\le (1-y)^{-1} F_{\le m}(T,u).
\]
When $\epsilon=0$, we can keep $p$ fixed throughout.

When $r=1$, we have $w\in s(V^2)$ and $\epsilon=1$.
The coefficient $e^{-u(r-1)}$ is now one, so we use induction
on $p$ to obtain
\[
 F_p(\bar T,u)\le F_p(T,u)+F_{p-1}(\bar T,u)
 \le\sum_{i=0}^p F_i(T,u).
\]
Summing over $p\le\min(m,N)$ gives a factor at most $N+1$.

For $v\in V^{x+1}$ the factor for removing $v$ is
$(1-e^{-ux})^{-1}$. For $sv$ the factor is
$(1-e^{-u(x-1)})^{-1}$ if $x>1$ and $N+1$ if $x=1$.
Multiplying over all pairs with $x\le\ell$ gives $Q_\ell(u)$.
In the second quotient $\epsilon=0$ throughout, so we retain
$p$ and get the factor $P_k(u)/P_\ell(u)\le P_k(u)$.
\end{proof}

\subsection{Interpolation of finite sums}
In $C_\ell$ every shifted factor has degree at least $\ell+1$.
Consequently
\begin{equation}\label{eq:cut}
 F(C_\ell,u)=F_{\le m}(C_\ell,u)
 \quad\text{whenever }m\ge N/(\ell+1).
\end{equation}
To obtain a lower bound at $u=0$, consider a finite sum
$S(u)=\sum_{j=0}^N d_je^{-uj}$ with $d_j\ge0$.
Let $0\le t<\beta<\gamma$ and $\xi=(\gamma-\beta)/(\gamma-t)$.
Since $\beta=\xi t+(1-\xi)\gamma$, H\"older's inequality gives
\begin{equation}\label{eq:holder}
 S(\beta)=\sum_{j=0}^N(d_je^{-tj})^\xi(d_je^{-\gamma j})^{1-\xi}
 \le S(t)^\xi S(\gamma)^{1-\xi}.
\end{equation}
The coefficients $d_j$ must be the same at all three arguments
but may depend on $N$. In particular we can take $S(u)=F(T,u;z)$
with $z$ depending on $N$. A lower bound for $S(\beta)$ and an upper bound
for $S(\gamma)$ then give a lower bound for $S(t)$.

\begin{lemma}\label{lem:interp}
Let $1\le\ell\le k$, $m\ge N/(\ell+1)$ and $0<t<\gamma$.
Then
\begin{equation}\label{eq:first}
 F(C_\ell,t)\le Q_\ell(t) B_{LX}(N,m)^{1-t/\gamma}
 F(C,\gamma)^{t/\gamma}.
\end{equation}
For $t<\beta<\gamma$, let $\xi=(\gamma-\beta)/(\gamma-t)$.
Then for every integer $p\ge0$,
\begin{equation}\label{eq:merged}
 \begin{aligned}
 F_p(E_{\ell,k},\beta)
 &\le P_k(\beta) Q_\ell(t)^\xi B_{LX}(N,m)^{1-\beta/\gamma}\\
 &\quad\cdot F(C,\gamma)^{\xi t/\gamma}
 F_p(C_\ell,\gamma)^{1-\xi}.
 \end{aligned}
\end{equation}
\end{lemma}

\begin{proof}
By \eqref{eq:cut} and \eqref{eq:quot},
$F(C_\ell,t)\le Q_\ell(t) F_{\le m}(C,t)$.
Apply \eqref{eq:holder} at $0,t,\gamma$ to $F_{\le m}(C,u)$
and use $F_{\le m}(C,\gamma)\le F(C,\gamma)$ to get \eqref{eq:first}.
Next apply \eqref{eq:holder} at $t,\beta,\gamma$ to $F_p(C_\ell,u)$.
Using the second inequality in \eqref{eq:quot} and
$F_p(C_\ell,t)\le F(C_\ell,t)$ gives
\[
 F_p(E_{\ell,k},\beta)
 \le P_k(\beta) F(C_\ell,t)^\xi F_p(C_\ell,\gamma)^{1-\xi}.
\]
Substitute \eqref{eq:first} and use
$\xi(1-t/\gamma)=1-\beta/\gamma$.
\end{proof}

\section{Estimates for the two loop spaces}\label{sec:est}

We first bound $B_{LX}(N)$ from above in terms of $B_{\Omega X}(N)$.
For the lower bound we estimate the number of closed generators
in $C_\ell$ and determine which degrees contribute to the growth
of $B_{\Omega X}(N)$.

\subsection{An upper bound and a recurrence}
\begin{lemma}\label{lem:support}
For $X$ as in Section~1 we have
\begin{equation}\label{eq:support}
 B_{LX}(N)\le\sum_{j=0}^N\dim C^j\le e^{o(N)} B_{\Omega X}(N).
\end{equation}
\end{lemma}

\begin{proof}
Fix a homogeneous basis of $V$. To each basis monomial of $C$
of degree at most $N$ associate the set $S$ of basis elements
$v$ for which $v$ or $sv$ occurs. The product of the $sv$ for
$v\in S$, each taken once in a fixed order, is a basis monomial
of $\Lambda sV$ of degree at most $N$. Thus there are at most
$B_{\Omega X}(N)$ possible sets $S$.

For fixed $S$ give degree $j$ weight $e^{-uj}$, where $u>0$.
Allowing arbitrary powers of both $v$ and $sv$ but excluding
the constant term for each $v\in S$, we bound the total weight by
\[
 \prod_{v\in S}\big((1-e^{-u|sv|})^{-2}-1\big).
\]
Here we used $|v|>|sv|$. The factors tend to zero as $|v|\to\infty$.
Since $V$ has finite type, only finitely many exceed one. Thus the
product is bounded by a constant $C_u$ independent of $S$ and $N$.
Each monomial through degree $N$ has weight at least $e^{-uN}$, so
\[
 \sum_{j=0}^N\dim C^j\le C_u e^{uN}B_{\Omega X}(N).
\]
Taking logarithms and dividing by $N$ gives
\[
 \limsup_{N\to\infty}\frac1N\log
 \frac{\sum_{j=0}^N\dim C^j}{B_{\Omega X}(N)}\le u.
\]
Now let $u\downarrow0$.
\end{proof}

To estimate the number of closed generators, we count the
decomposable monomials that can occur in $d_\ell v$. We allow
a general weight $e^{-f(x)}$ so that in Lemma~\ref{lem:finite}
we can bound the total degree of a product.

\begin{lemma}\label{lem:rec}
Let $0\le\ell<r$ be integers. Let $f$ be nonnegative and
nondecreasing on $\{0,\ldots,r\}$, and suppose that $f$ is
superadditive, that is,
\[
 f(i+j)\ge f(i)+f(j)\quad(0\le i,j,\ i+j\le r).
\]
Then
\begin{equation}\label{eq:rec}
 \sum_{\ell<x\le r}z_\ell(x)e^{-f(x)}\le\frac18
 \quad\Longrightarrow\quad
 \sum_{\ell<x\le r}a_x e^{-f(x)}\le\frac14 .
\end{equation}
\end{lemma}

\begin{proof}
Assume the first inequality in \eqref{eq:rec} and let
\[
 T_i=\sum_{\ell<x\le i}a_x e^{-f(x)}\quad(\ell\le i\le r).
\]
The rank $a_x-z_\ell(x)$ of $d_\ell$ on $V^{x+1}$ is at most
the dimension of the space of decomposables in degree $x+2$.
Each monomial in that space has $h\ge2$ factors of degrees
$x_j+1$ with $x_j>\ell$. Then
\[
 \sum_{j=1}^h x_j=x+2-h\le x,\quad x_j<x,\quad
 e^{-f(x)}\le\prod_{j=1}^h e^{-f(x_j)} .
\]
We count the monomials by ordered words in a homogeneous basis.
Each word determines $x$ by its total degree. Thus, when summing
over $\ell<x\le i$, we may bound the contribution of the ranks
by counting all words of length at least two with $\ell<x_j<i$.
The closed generators contribute at most $1/8$ to $T_i$ by
hypothesis. Hence for $T_{i-1}<1$,
\[
 T_i\le\frac18+\sum_{h\ge2}T_{i-1}^h
      =\frac18+\frac{T_{i-1}^2}{1-T_{i-1}} .
\]
Since $T_\ell=0$ and $1/8+(1/4)^2/(1-1/4)<1/4$, induction gives
$T_i\le1/4$ for $\ell\le i\le r$.
\end{proof}

\begin{corollary}\label{cor:bound}
If the hypothesis of Theorem~\ref{thm:A} holds, then both
$B_{LX}(N)$ and $B_{\Omega X}(N)$ grow at most exponentially.
\end{corollary}

\begin{proof}
By \eqref{eq:support} we need only consider the case where
$B_{LX}(N)$ grows at most exponentially. The constant loops give
$\dim H_j(X)\le\dim H_j(LX)$. Applying \cite[Proposition~2]{FHT09}
to a CW complex homotopy equivalent to $X$, we deduce that
$a_x=\dim(\pi_{x+1}(X)\otimes\Q)$ grows at most exponentially.
Choose $u>0$ with $\sum_{x\ge1}a_x e^{-ux}<\infty$.
By \eqref{eq:prod}, $\log B_{\Omega X}(N)\le uN+O(1)$.
\end{proof}

\subsection{The choice of a subsequence}
From now until the end of Section~\ref{sec:positive} we assume
the hypothesis of Theorem~\ref{thm:A}. As $a_x\le B_{\Omega X}(x)$,
Corollary~\ref{cor:bound} gives $A>0$ with
$a_x\le e^{Ax}$ for all $x\ge1$. Starting with any sequence
of integers tending to infinity, pass to a subsequence on which
\[
 b=\lim_N\frac{\log B_{LX}(N)}N,\quad
 c=\lim_N\frac{\log B_{\Omega X}(N)}N
\]
exist. By Lemma~\ref{lem:support}, $0\le b\le c<\infty$.
We will prove $b\ge c$.

Let $n=\lfloor N/\log N\rfloor$. In a product of degree at most $N$,
at most $\log N$ factors can have shifted degree greater than $n$.
For $x\le n$ we estimate the number of products of $h$ distinct
elements of a basis of $(sV)^x$.
For integers $a\ge h\ge1$,
\begin{equation}\label{eq:choose}
 \binom ah=\prod_{i=0}^{h-1}\frac{a-i}{h-i}\ge (a/h)^h .
\end{equation}
Thus, when $a_x>0$ and $1\le h\le\min\{a_x,N\}$,
\[
 \log\binom{a_x}h\ge h\log(a_x/N)=hx\;r_{N,x},\quad
 r_{N,x}=\frac{\log(a_x/N)}x .
\]
The lower bound per unit of degree is $r_{N,x}$.
For each positive integer $K$ we compare the ranges $x\le n$
and $x\le K\log N$. Omitting degrees with $a_x=0$, let
\[
 \begin{aligned}
 R_N&=\max\big(\{0\}\cup\{r_{N,x}:1\le x\le n\}\big),\\
 r_N(K)&=\max\big(\{0\}\cup\{r_{N,x}:1\le x\le K\log N\}\big).
 \end{aligned}
\]
The maxima lie in $[0,A]$. Passing to a diagonal subsequence,
we may assume
\begin{equation}\label{eq:r}
 R_N\longrightarrow R,\quad r_N(K)\longrightarrow r(K)
 \quad\text{for every positive integer }K.
\end{equation}
For each fixed $K$, eventually $K\log N<n$, so $r(K)\le R$.
Also $r(K)$ is nondecreasing in $K$. Until we finish the proof
of Theorem~\ref{thm:A}, all limits in $N$ are taken along the
chosen subsequence or a further subsequence.

To use \eqref{eq:quot}, we need the logarithms of the factors
$P_k(u)$ and $Q_\ell(u)$ to be $o(N)$. For Theorem~\ref{thm:B}
we need the sharper bound $\log P_n(u)=o(n)$ when $u>R$.

\begin{lemma}\label{lem:small}
Let $\ell_0=\lfloor(\log N)/(2A)\rfloor$. For fixed positive
$u$ and fixed $K$,
\[
 \begin{aligned}
 \log Q_{\ell_0}(u)&=o(N),\\
 \log Q_{\lfloor K\log N\rfloor}(u)&=o(N) &&\text{if }u>r(K),\\
 \log P_n(u)&=o(n) &&\text{if }u>R .
 \end{aligned}
\]
\end{lemma}

\begin{proof}
By \eqref{eq:prod} and the same estimate for $e^{-u(x-1)}$,
\[
 \log Q_k(u)\le a_1\log(N+1)+
 \frac{1+e^u}{1-e^{-u}}\sum_{x=1}^k a_x e^{-ux}.
\]
When $x\le\ell_0$ we have $a_x\le\sqrt N$, so the sum over
$x\le\ell_0$ is $O_u(\sqrt N)$. If $u>R$, set $\epsilon=(u-R)/2$.
For large $N$, $R_N\le u-\epsilon$. Therefore
\[
 \sum_{\ell_0<x\le n}a_x e^{-ux}
 \le N\sum_{x>\ell_0}e^{-\epsilon x}
 =O_\epsilon(N^{1-\epsilon/(2A)}).
\]
Both bounds are $o(N/\log N)$, giving the assertion for $P_n$.
For $u>r(K)$ take $\epsilon=(u-r(K))/2$ and use $r_N(K)$ in
place of $R_N$, summing up to $\lfloor K\log N\rfloor$.
\end{proof}

\subsection{Generators in shifted degrees greater than $n$}
For $u>R$, the estimate for $P_n(u)$ controls the contribution of
shifted degrees at most $n$ to a sum weighted by $e^{-uj}$.
For $x>n$, even a single term $a_x e^{-ux}$ can be exponentially
large in $N$. We must also decide which of the degrees $x>n$ can
occur together in a product.

For $v\ge0$ define
\begin{equation}\label{eq:W}
 W_N(v)=\frac1N\max_{\substack{x_i>n\\\sum_i x_i\le N}}
 \sum_i\big(\log a_{x_i}-(R+v)x_i\big).
\end{equation}
We take the maximum over finite sequences with $a_{x_i}>0$,
allowing repetitions. The empty sequence contributes zero.

For each sequence in \eqref{eq:W} the normalized sum is affine
in $v$ with slope $-\sum_i x_i/N\in[-1,0]$. Hence $W_N$ is convex,
nonincreasing and $1$-Lipschitz, with $0\le W_N\le A$.
On a further diagonal subsequence $W_N$ converges at every
nonnegative rational argument. For any real $v\ge0$ and
rational $w\ge0$, $|W_N(v)-W_N(w)|\le |v-w|$ for every $N$.
Approximating $v$ by such $w$ shows that $W_N(v)$ is Cauchy. Thus
\begin{equation}\label{eq:Wlim}
 W(v)=\lim_N W_N(v)\quad(v\ge0)
\end{equation}
exists on the same subsequence. The limit $W$ is convex,
nonincreasing and $1$-Lipschitz.

In estimating the sums for $C_\ell$ we will give each shifted
factor the additional weight $N^\theta$. The restrictions on
$\theta$ involve only degrees at most $n$.

\begin{lemma}\label{lem:upper}
For $\gamma=R+v$ with $v>0$,
\begin{equation}\label{eq:upper}
 \limsup_N\frac{\log F(C,\gamma)}N\le W(v),\quad
 c\le R+W(0).
\end{equation}
Let $\theta\ge0$ be fixed and $1\le\ell<n$ depend on $N$.
If
\begin{equation}\label{eq:small}
 N^\theta e^{-\gamma(\ell+1)}\le1/2,\quad
 N^\theta\sum_{\ell<x\le n}a_x e^{-\gamma x}=o(N)
\end{equation}
for all sufficiently large $N$ on the subsequence, then
\begin{equation}\label{eq:marked}
 \begin{aligned}
 \frac{\log F(C_\ell,\gamma;N^\theta)}N&\le W(v)+o(1),\\
 \frac{\log F_p(C_\ell,\gamma)}N&\le W(v)-\theta\frac{p\log N}N+o(1).
 \end{aligned}
\end{equation}
The error in the second bound is independent of $p$.
\end{lemma}

\begin{proof}
We count basis monomials through degree $N$ before taking
cohomology. A factor from $V^{x+1}$ or $(sV)^x$ contributes
at least $x$ to the degree. Consider the part of a monomial
with $x>n$. For fixed $x_1,\ldots,x_h>n$ with $\sum_i x_i\le N$,
the total weight of the possible products, allowing both types
of factors, is at most
\[
 (2N^\theta)^h\prod_{i=1}^h a_{x_i}e^{-\gamma x_i}
 \le(2N^\theta)^h e^{NW_N(v)}.
\]
There are at most $N^h$ choices for the sequence of degrees.
As $h\le\log N$, summing over $h$ and the degrees gives the
upper bound
\[
 e^{NW_N(v)}\sum_{0\le h\le\log N}(2N^{1+\theta})^h
 =\exp\big(NW_N(v)+o(N)\big).
\]

For $C$ and $\theta=0$ the remaining factors contribute at most
$P_n(\gamma)^2$, by allowing arbitrary powers. The logarithm of
$P_n(\gamma)$ is $o(n)$ by Lemma~\ref{lem:small}. As
$\Lambda sV$ is the subspace of cochains with only shifted factors,
\[
 \max\{F(C,\gamma),e^{-\gamma N}B_{\Omega X}(N)\}
 \le\sum_{j=0}^N e^{-\gamma j}\dim C^j
 \le \exp(NW_N(v)+o(N)).
\]
We obtain the first bound in \eqref{eq:upper} and $c\le R+v+W(v)$.
Let $v\downarrow0$.

For $C_\ell$ and $z=N^\theta$, the logarithm of the contribution
from $\ell<x\le n$ is at most
\[
 -2\sum_{\ell<x\le n}a_x\log(1-ze^{-\gamma x})
 \le 4z\sum_{\ell<x\le n}a_x e^{-\gamma x}=o(N),
\]
by \eqref{eq:small} and $-\log(1-y)\le2y$ for $0\le y\le1/2$.
Now $z^p F_p(C_\ell,\gamma)\le F(C_\ell,\gamma;z)$ gives
the second bound in \eqref{eq:marked}.
\end{proof}

For the lower bounds we must count distinct products even in
odd degrees. Fix $v\ge0$ with $R+v>0$ and take a sequence attaining
$W_N(v)$. Discard the terms with zero contribution. If $x$ occurs
$h_x>0$ times, then $a_x>e^{(R+v)x}$. Since $x>n$ and
$\sum_x h_x\le\log N$, we have $a_x\ge h_x$ for large $N$.
Choosing $h_x$ distinct basis elements in each $(sV)^x$ gives
by \eqref{eq:choose}
\begin{equation}\label{eq:realize}
 \log\prod_{h_x>0}\binom{a_x}{h_x}
 \ge\sum_{h_x>0}h_x\log a_x-O(\log N\log\log N).
\end{equation}
Indeed, the loss is at most $\sum_{h_x>0} h_x\log h_x$.
The same estimate holds for a subspace of $(sV)^x$ in each
degree, with $a_x$ replaced by the dimension of the subspace,
provided the dimension is at least $h_x$.

\subsection{The two cases}
By \eqref{eq:upper} we need only prove $b\ge R+W(0)$.
To explain the lower bound, suppose first that $R>0$. Take a
sequence $x_1,\ldots,x_h$ attaining $W_N(0)$, discard terms with
zero contribution and write $s=\sum_i x_i$. Then
\[
 \sum_{i=1}^h\log a_{x_i}=NW_N(0)+Rs.
\]
By \eqref{eq:realize} the logarithm of the number of distinct
products in $\Lambda sV$ is at least $NW(0)+Rs-o(N)$. We still
need to gain $R(N-s)$ from degrees at most $n$ and to pass from
products to cohomology classes.

Giving each shifted factor weight $N^\theta$ adds
$\theta\log N/x$ to $r_{N,x}$, hence at least $\theta/K$ for
$x\le K\log N$. We therefore compare $R-r(K)$ with $1/K$. Write
\begin{equation}\label{eq:delta}
 \delta_K=R-r(K),\quad D_*=\liminf_{K\to\infty}K\delta_K .
\end{equation}
If $D_*=0$ and $R>0$, even an arbitrarily small fixed $\theta>0$
makes the weighted maximum exceed $R$ for large $N$. We use the
increase in Section~\ref{sec:zero}, where we also treat $R=0$.
For $D_*>0$ we use Lemma~\ref{lem:rec} in
Section~\ref{sec:positive} to count products of closed generators
and obtain the bound with $p$ restricted as in \eqref{eq:power}.

\section{The comparison when \texorpdfstring{$D_*=0$}{D*=0}}\label{sec:zero}

Take $k=n$ in the second quotient. By Lemma~\ref{lem:cycles},
the shifted generators of degree at most $n$ in $E_{\ell,n}$
are closed. To include higher degrees we estimate the rank of
the differential on all products of shifted generators.

\subsection{Products of shifted generators}
Fix $\beta,\theta>0$ and set $z=N^\theta$. For $1\le\ell\le n$
give a basis monomial of $E_{\ell,n}$ of degree $j$ with $p$
shifted factors the weight $e^{-\beta j}z^p$. In the subalgebra
$U=\Lambda s(V^{>\ell+1})$ let $G$ be the total weight of the basis
monomials of degree at most $N$.

\begin{lemma}\label{lem:pure}
Uniformly for $1\le\ell\le n$ we have
\[
 F(E_{\ell,n},\beta;z)\ge (1-o(1))G .
\]
\end{lemma}

\begin{proof}
Let $I$ be the ideal generated by $V^{\ge n+2}$.
As vector spaces $E_{\ell,n}=U\oplus I$. Since $D(E_{\ell,n})\subset I$
by \eqref{eq:diff}, no nonzero element of $U$ is a boundary.
On the summand with $p$ shifted factors,
$\ker(D\colon U^j_{(p)}\to I^{j+1}_{(p)})$ therefore injects into
$H^j((E_{\ell,n})_{(p)})$. By rank and nullity,
\[
 \dim U^j_{(p)}\le\dim H^j((E_{\ell,n})_{(p)})+\dim I^{j+1}_{(p)} .
\]
Let $T$ be the total weight of the basis monomials in $I$
through degree $N+1$. Multiply by $z^pe^{-\beta j}$ and sum over
$j\le N$ and $p$ to obtain
\begin{equation}\label{eq:rank}
 G\le F(E_{\ell,n},\beta;z)+e^\beta T .
\end{equation}

We show that $T=o(G)$. Fix an ordered homogeneous basis of $V$
and the induced basis of $sV$. In each monomial counted in $T$,
choose the first unshifted factor $v$ in the prescribed order.
Then $x=|sv|>n$ and $sv$ survives in $E_{\ell,n}$ since $\ell\le n$.
\begin{itemize}
\item If $sv$ does not occur, replace one copy of $v$ by $sv$.
The degree decreases by one and the number of shifted factors
increases by one.
\item If $sv$ already occurs, delete one copy of $v$.
The degree decreases by $x+1$ and the number of shifted factors
is unchanged.
\end{itemize}
In either case we obtain a nonzero monomial of degree at most $N$
containing $sv$. We never square an odd generator and disregard
signs when ordering the factors.

Given the resulting monomial, $sv$ and the case, we recover the
original monomial uniquely. As $x>n$, there are at most $N/(n+1)$
choices for $sv$. The ratio of the original weight to the new
weight is $e^{-\beta}/z$ in the first case and $e^{-\beta(x+1)}$
in the second. Since the resulting monomial may still belong to
$I$, we sum over all monomials through degree $N$ and obtain
\[
 T\le\frac{N}{n+1}
 \left(\frac{e^{-\beta}}z+e^{-\beta(n+2)}\right)(G+T).
\]
Since $N/(n+1)\le\log N$ and $z=N^\theta$, the coefficient of
$G+T$ is at most $1/2$ for large $N$. Moving the term in $T$ to
the left gives
\[
 \frac TG\le 2\log N\left(e^{-\beta}N^{-\theta}+e^{-\beta(n+2)}\right)
 =o(1)
\]
uniformly in $\ell$. The result follows from \eqref{eq:rank}.
\end{proof}

\subsection{The lower bound}
Take $\ell=\ell_0=\lfloor(\log N)/(2A)\rfloor$ as in
Lemma~\ref{lem:small}. In $C_\ell$ we have $p\le N/(\ell+1)$
through degree $N$. Bounding $z^p$ first and using the first
inequality in \eqref{eq:quot} with $m=N$, we get, for fixed $t>0$,
\begin{equation}\label{eq:low}
 \begin{aligned}
 F(C_\ell,t;z)&\le z^{N/(\ell+1)}Q_\ell(t)B_{LX}(N),\\
 \limsup_N\frac{\log F(C_\ell,t;z)}N&\le b+2A\theta.
 \end{aligned}
\end{equation}
Here $\log z/(\ell+1)\le2A\theta$ and $\log Q_\ell(t)=o(N)$.

Since the second inequality in \eqref{eq:quot} holds for each
$p$, we can multiply by $z^p$ before summing. Thus
\[
 F(E_{\ell,n},\beta;z)\le P_n(\beta)F(C_\ell,\beta;z).
\]
For $\beta>R$, Lemmas~\ref{lem:pure} and~\ref{lem:small} now give
\begin{equation}\label{eq:fromG}
 F(C_\ell,\beta;z)\ge\frac{(1-o(1))G}{P_n(\beta)},\quad
 \log P_n(\beta)=o(N).
\end{equation}

\begin{proposition}\label{prop:zero}
If $D_*=0$, then $b\ge R+W(0)$.
\end{proposition}

\begin{proof}
Suppose first that $R=0$. For $\beta>0$ choose a sequence attaining
$W_N(\beta)$ and discard terms with nonpositive contribution.
By \eqref{eq:realize}, counting only the corresponding products
in $G$ gives $\log G\ge NW_N(\beta)-o(N)$ since $z\ge1$.
Taking $t=\beta$ in \eqref{eq:low} and using \eqref{eq:fromG}
gives $b+2A\theta\ge W(\beta)$. Let $\beta,\theta\downarrow0$.

Now suppose that $R>0$. Fix $\theta>0$ with $2A\theta<R$.
Since $D_*=0$, we can choose $K$ arbitrarily large with
$K\delta_K<\theta/2$. Fix such a $K$ with $r(K)>0$.
For large $N$ a degree attaining $r_N(K)$ exceeds $\ell$, since
$a_y\le\sqrt N$ for $y\le\ell$. With $z=N^\theta$ the maximum
\[
 \lambda_N=\max_{\ell<y\le n,\ a_y>0}
 \left(r_{N,y}+\frac{\theta\log N}{y}\right)
\]
therefore satisfies
\[
 r_N(K)+\theta/K\le\lambda_N\le R_N+2A\theta .
\]
On a further subsequence $\lambda_N\to\lambda$ with
$R+\theta/(2K)\le\lambda\le R+2A\theta$.
Choose $x$ attaining $\lambda_N$. For large $N$,
$r_{N,x}\ge\lambda_N-2A\theta>0$, so $a_x>N$.

Fix $R<\beta<\lambda<\gamma$. We first bound
$F(C_\ell,\gamma;z)$ from above. For $\ell<y\le n$ we have
$za_y\le Ne^{\lambda_N y}$.
Since $\gamma>2A\theta$ and
$\gamma-\lambda_N\ge(\gamma-\lambda)/2$ for large $N$,
\[
 \begin{aligned}
 z e^{-\gamma(\ell+1)}&\le N^{\theta-\gamma/(2A)}\longrightarrow0,\\
 z\sum_{\ell<y\le n}a_y e^{-\gamma y}
 &\le N\sum_{y>\ell}e^{-(\gamma-\lambda)y/2}=o(N).
 \end{aligned}
\]
Thus \eqref{eq:small} holds and \eqref{eq:marked} applies.

To bound $G$ from below at $\beta$ we use a sequence attaining
$W_N(\gamma-R)$. Thus the same term $W(\gamma-R)$ occurs
in both bounds when we interpolate. Discard the terms with zero
contribution and let $s$ be the sum of the remaining degrees. By \eqref{eq:realize} the
logarithm of the number of products is at least
$NW_N(\gamma-R)+\gamma s-o(N)$. Set $h=\lfloor(N-s)/x\rfloor$.
Multiply each product by all products of $h$ distinct elements
of a basis of $(sV)^x$. Since $x\le n$ and the original degrees
exceed $n$, the new products are distinct. By \eqref{eq:choose},
with the empty product for $h=0$,
\[
 \log\binom{a_x}h+h\log z\ge h\log(a_xz/N)=hx\lambda_N .
\]
Since $\gamma>\lambda$ and $0\le N-s-hx<x\le n=o(N)$, we get
\[
 \begin{aligned}
 \frac{\log G}N
 &\ge W_N(\gamma-R)+(\gamma-\beta)\frac{s}N
       +(\lambda_N-\beta)\frac{hx}N-o(1)\\
 &\ge W(\gamma-R)+\lambda-\beta-o(1).
 \end{aligned}
\]
The first inequality uses the weight $e^{-\beta(s+hx)}z^h$
as a lower bound since $z\ge1$. The second follows from
$\lambda_N\to\lambda$ and $(s+hx)/N\to1$.

Apply \eqref{eq:holder} to $F(C_\ell,u;z)$ at $0<t<\beta<\gamma$.
Take logarithms and divide by $N$. At $\beta$ we use
\eqref{eq:fromG} and the estimate for $G$ to bound the lower limit.
At $t$ and $\gamma$ we use \eqref{eq:low} and \eqref{eq:marked},
respectively, to bound the upper limits. We obtain
\[
 W(\gamma-R)+\lambda-\beta
 \le \frac{\gamma-\beta}{\gamma-t}(b+2A\theta)
     +\frac{\beta-t}{\gamma-t}W(\gamma-R).
\]
Subtracting $W(\gamma-R)$ gives
\[
 \lambda-\beta\le
 \frac{\gamma-\beta}{\gamma-t}\big(b+2A\theta-W(\gamma-R)\big).
\]
Keep $\beta$ fixed and let $t\downarrow0$ and $\gamma\downarrow\lambda$.
Dividing by $\lambda-\beta>0$ and using the Lipschitz bound for
$W$ gives
\[
 b+2A\theta\ge W(\lambda-R)+\lambda\ge W(0)+R.
\]
The choice of the further subsequence may depend on $\theta$,
but $b,R,W$ are unchanged. Let $\theta\downarrow0$.
\end{proof}

\section{The comparison when \texorpdfstring{$D_*>0$}{D*>0}}\label{sec:positive}

Assume $D_*>0$. Since $0\le r(L)\le R$ and $r(L)$ is nondecreasing,
equality $r(L)=R$ for any $L$ would give $D_*=0$. Hence
$R>0$ and $\delta_L>0$ for every $L$. For Theorem~\ref{thm:B}
we need the following lower bound with a restriction on $p$.

\begin{proposition}\label{prop:positive}
On the subsequence chosen in Section~\ref{sec:est}, if $D_*>0$,
then for every $\eta>0$,
\[
 \liminf_N\frac1N\log B_{LX}\left(N,\frac{\eta N}{\log N}\right)
 \ge R+W(0).
\]
\end{proposition}

Fix $\eta>0$ and write
\[
 m=\frac{\eta N}{\log N},\quad b_\eta=\liminf_N\frac{\log B_{LX}(N,m)}N .
\]
All limits in $N$ refer to the subsequence of Section~\ref{sec:est}.
For each fixed integer $L>1/\eta$ take $\ell=\lfloor L\log N\rfloor$.
We have
\[
 \frac{N}{\ell+1}<\frac{N}{L\log N}<m.
\]
Hence we can use $B_{LX}(N,m)$ in both estimates of
Lemma~\ref{lem:interp}.

\subsection{Closed generators in degrees greater than $n$}
To count products of cycles we replace $a_x$ in \eqref{eq:W}
by $z_\ell(x)=\dim sZ_\ell(x)$. For large $N$ we have $\ell<n$.
We also vary the bound $s$ on the total degree to obtain the
superadditivity needed in Lemma~\ref{lem:rec}. For $v\ge0$ and
integers $0\le s\le N$ let
\[
 W_{N,\ell}(v;s)=\frac1N\max_{\substack{x_i>n\\\sum_i x_i\le s}}
 \sum_i\big(\log z_\ell(x_i)-(R+v)x_i\big).
\]
We require $z_\ell(x_i)>0$ and again allow the empty sequence.
The maximum is nondecreasing in $s$. Concatenating two sequences gives
\begin{equation}\label{eq:concat}
 W_{N,\ell}(v;s_1)+W_{N,\ell}(v;s_2)
 \le W_{N,\ell}(v;s_1+s_2)\quad(s_1+s_2\le N).
\end{equation}

\begin{lemma}\label{lem:finite}
For fixed $L$ and $v>1/L$, all sufficiently large $N$ on the
chosen subsequence satisfy
\begin{equation}\label{eq:finite}
 0\le W_N(v)-W_{N,\ell}(v;N)\le\frac{\log n}{n}.
\end{equation}
\end{lemma}

\begin{proof}
The first inequality follows from $z_\ell(x)\le a_x$.
For the second, set $\varepsilon_N=(\log n)/n$ and define
\[
 f(s)=(R+v+\varepsilon_N)s+NW_{N,\ell}(v;s)
 \quad(0\le s\le N).
\]
By \eqref{eq:concat}, $f$ is superadditive. Also $f$ is nonnegative
and nondecreasing. To apply \eqref{eq:rec} we split the sum at $n$.
For $\ell<x\le n$ we have $x>L\log N$, so
\[
 z_\ell(x)\le a_x\le Ne^{R_Nx}\le e^{(R_N+1/L)x}.
\]
Since $R+v-R_N-1/L\ge(v-1/L)/2$ for large $N$,
\[
 \sum_{\ell<x\le n}z_\ell(x)e^{-f(x)}
 \le\sum_{x>\ell} e^{-(v-1/L)x/2}\longrightarrow0 .
\]
For $n<x\le N$ with $z_\ell(x)>0$, taking the single degree $x$ gives
$\log z_\ell(x)\le(R+v)x+NW_{N,\ell}(v;x)$. Consequently
\[
 \sum_{n<x\le N}z_\ell(x)e^{-f(x)}
 \le\sum_{x>n}e^{-\varepsilon_Nx}
 =\frac{e^{-\varepsilon_N n}}{e^{\varepsilon_N}-1}
 \le\frac1{\log n}.
\]
The two sums together are eventually less than $1/8$.
By \eqref{eq:rec} with $r=N$ each $a_x e^{-f(x)}$ for
$\ell<x\le N$ is at most $1/4$. In particular
\[
 \log a_x-(R+v)x\le NW_{N,\ell}(v;x)+\varepsilon_Nx
 \quad(n<x\le N).
\]
Sum over any sequence with $x_i>n$ and $\sum_i x_i\le N$.
Superadditivity and monotonicity give
$\sum_i W_{N,\ell}(v;x_i)\le W_{N,\ell}(v;N)$.
Taking the maximum and dividing by $N$ proves \eqref{eq:finite}.
\end{proof}

The Lipschitz bound gives $W(0)-W(2/L)\le2/L$. In
Lemma~\ref{lem:mixed} we divide the error by $\delta_K$, which
can be of order $1/L$. Comparing the maxima at $2/L$ and $4/L$
allows us to reduce the error to $o(1/L)$.

\begin{lemma}\label{lem:convex}
Let $e_L=W(0)-2W(2/L)+W(4/L)$. Then $e_L\ge0$ and
$e_L=o(1/L)$ as $L\to\infty$. For fixed $L$ and all large $N$,
there is an $s_N\le N$ with at least
\begin{equation}\label{eq:many}
 \exp\big(N(W(0)-e_L)+Rs_N-o(N)\big)
\end{equation}
linearly independent classes in $H^{s_N}(C_\ell)$ represented by
products of the same number of factors from $sZ_\ell(x)$ with $x>n$.
The classes remain independent in $H^{s_N}(E_{\ell,k})$ for $k\ge\ell$.
\end{lemma}

\begin{proof}
For $v>0$ the slope $q(v)=(W(v)-W(0))/v$ of the secant line
is nondecreasing in $v$ by convexity. Moreover, $-1\le q(v)\le0$
since $W$ is nonincreasing and $1$-Lipschitz. Hence $q(v)$ has
a finite limit as $v\downarrow0$. Taking $v=2/L$ gives
\[
 0\le e_L=2v\big(q(2v)-q(v)\big)=o(1/L).
\]

Fix $L$, set $v=2/L$ and choose a sequence attaining $W_{N,\ell}(v;N)$.
Discard the terms with zero contribution and let $s_N$ be the sum
of the remaining degrees. Using the same sequence in $W_N(2v)$
and $a_x\ge z_\ell(x)$ gives
\[
 W_N(2v)\ge W_{N,\ell}(v;N)-v s_N/N .
\]
If $x$ occurs $h_x>0$ times, choose $h_x$ distinct elements from
a basis of $sZ_\ell(x)$. Since $z_\ell(x)>e^{(R+v)x}$ and
$\sum_x h_x=O(\log N)$, the count in \eqref{eq:realize} gives
\[
 \begin{aligned}
 \log\prod_{h_x>0}\binom{z_\ell(x)}{h_x}
 &\ge NW_{N,\ell}(v;N)+(R+v)s_N-o(N)\\
 &\ge N\big(2W_{N,\ell}(v;N)-W_N(2v)\big)+Rs_N-o(N)\\
 &=N(W(0)-e_L)+Rs_N-o(N).
 \end{aligned}
\]
The last equality follows from \eqref{eq:finite} and \eqref{eq:Wlim}
since $v=2/L>1/L$ and $L$ is fixed. All products have degree $s_N$
and $\sum_x h_x$ factors. By Lemma~\ref{lem:cycles} their classes
are independent in $H^*(C_\ell)$ and in $H^*(E_{\ell,k})$.
For the empty sequence we take the unit in degree zero.
\end{proof}

We use the remaining degree $N-s_N$ in both cases below.
Let $\ell<x\le n$ and $k\ge\ell$. Suppose that a subspace
$U\subset s(V^{x+1})$ of dimension at least $N$ consists of
cycles in $E_{\ell,k}$. Set
\[
 d=\lfloor(N-s_N)/x\rfloor,\quad 0\le N-s_N-dx<x\le n=o(N).
\]
Multiply each product in \eqref{eq:many} by all products of $d$
distinct elements of a basis of $U$, using the unit if $d=0$.
Extend the chosen bases in each degree to bases of $sV$. Since
the original factors have degrees greater than $n$ and the new
ones have degree $x\le n$, the projection in the proof of
Lemma~\ref{lem:cycles} sends all the products to distinct basis
monomials. Thus we obtain $\binom{\dim U}d$ independent classes
for each original product, all in degree $s_N+dx$ and with the
same number $p\ge d$ of shifted factors.

By \eqref{eq:choose}, $\log\binom{\dim U}d\ge d\log(\dim U/N)$
since $d\le N$. The bound also holds for $d=0$. As
$e^{-\beta(s_N+dx)}\ge e^{-\beta N}$ for $\beta>0$, we have
\begin{equation}\label{eq:lowerp}
 \log F_p(E_{\ell,k},\beta)
 \ge N(W(0)-e_L-\beta)+Rs_N+d\log(\dim U/N)-o(N).
\end{equation}

\subsection{The case \texorpdfstring{$D_*=\infty$}{D*=infinity}}
When $L\delta_L\to\infty$, the loss of $2/L$ in the exponent
will disappear after division by $\delta_L$. We can therefore
work in $C_\ell$ alone.

\begin{lemma}\label{lem:unbounded}
If $D_*=\infty$, then $b_\eta\ge W(0)+R$.
\end{lemma}

\begin{proof}
Fix $L$ large enough that $R>2/L$. Since $R_N-r_N(L)\to\delta_L>0$,
for large $N$ a degree $y$ attaining $R_N$ satisfies
$\ell<y\le n$ and $a_y e^{-R_N y}=N$. By the contrapositive
of \eqref{eq:rec} with $f(s)=R_Ns$ and $r=n$,
\[
 \sum_{\ell<x\le n}z_\ell(x)e^{-R_Nx}>\frac18 .
\]
Some $\ell<x\le n$ therefore satisfies
$z_\ell(x)e^{-R_Nx}>1/(8n)>1/N$ for large $N$.
Since $x>L\log N$ and $R_N>2/L$, we obtain
\[
 z_\ell(x)>\frac{e^{R_Nx}}N>e^{(R_N-1/L)x}>N .
\]

Apply \eqref{eq:lowerp} with $k=\ell$, $U=sZ_\ell(x)$ and
$\beta=t$, where $r(L)<t<R$. Since $E_{\ell,\ell}=C_\ell$ and
$\log(z_\ell(x)/N)\ge x(R_N-2/L)$, we have
\[
 \begin{aligned}
 \log F(C_\ell,t)
 &\ge N(W(0)-e_L)+Rs_N+(R_N-2/L)dx-tN-o(N)\\
 &\ge N\big(W(0)-e_L+R-2/L-t\big)-o(N).
 \end{aligned}
\]
Here we used $s_N+dx=N-o(N)$ and $R_N\to R$.
For $\gamma>R$, \eqref{eq:first},
Lemma~\ref{lem:small} and \eqref{eq:upper} give
\[
 \frac{\log F(C_\ell,t)}N
 \le (1-t/\gamma)\frac{\log B_{LX}(N,m)}N
       +(t/\gamma)W(\gamma-R)+o(1).
\]
Compare the two bounds and take the lower limit in $N$.
Letting $\gamma\downarrow R$ and then $t\downarrow r(L)$ gives
\[
 \frac{\delta_L}{R}(b_\eta-W(0))\ge \delta_L-e_L-2/L .
\]
Divide by $\delta_L$ and use $Le_L\to0$ and $L\delta_L\to\infty$
as $L\to\infty$.
\end{proof}

\subsection{The case \texorpdfstring{$0<D_*<\infty$}{0<D*<infinity}}
Now $\delta_L$ can be of order $1/L$ along a subsequence.
To avoid losing $2/L$, we choose $x$ attaining $r_N(K)$ for a
suitable $K>L$. Taking $k=x-1$ makes every element of $s(V^{x+1})$
a cycle in $E_{\ell,k}$. To compensate for $R-r(K)$ we use
the term $-\theta p\log N/N$ in \eqref{eq:marked}.

\begin{lemma}\label{lem:tail}
For $0<\theta<D_*$ and every sufficiently large fixed integer $L$,
\eqref{eq:small} holds for $\ell=\lfloor L\log N\rfloor$ and each
fixed $\gamma>R$. In particular \eqref{eq:marked} holds uniformly in $p$.
\end{lemma}

\begin{proof}
Choose $\theta<\theta'<D_*$. Take $L$ large enough that
\[
 LR>\theta,\quad \theta'L/(L+1)>\theta,\quad
 j\delta_j>\theta'\quad(j\ge L).
\]
The last condition follows from \eqref{eq:delta}.
For $\gamma>R$ we have $N^\theta e^{-\gamma(\ell+1)}
\le N^{\theta-\gamma L}\to0$. Take an integer $T>L$ with
$T(\gamma-R)/2>\theta$. Since $R_N\to R$,
\[
 N^\theta\sum_{T\log N<x\le n}a_x e^{-\gamma x}
 \le N^{1+\theta}\sum_{x>T\log N}e^{-(\gamma-R)x/2}=o(N).
\]
For $\ell<x\le T\log N$, set $j=\lceil x/\log N\rceil$.
Only the integers $L<j\le T$ occur. By \eqref{eq:r},
$r_N(j)\le R-\theta'/j$ simultaneously for all such $j$
once $N$ is large enough. As $x/j>(j-1)(\log N)/j$,
\[
 N^\theta a_x e^{-\gamma x}
 \le N^{1+\theta}e^{-\theta'x/j}e^{-(\gamma-R)x}
 \le N^{1+\theta-\theta'L/(L+1)}e^{-(\gamma-R)x}.
\]
Since $1+\theta-\theta'L/(L+1)<1$, summing gives $o(N)$.
Only $T$ and the lower bound on $N$ need depend on $\gamma$.
\end{proof}

We keep $L$ and $K$ fixed as $N$ tends to infinity.

\begin{lemma}\label{lem:mixed}
Fix $0<\theta<D_*$. Let $L$ be sufficiently large for
Lemma~\ref{lem:tail} to apply and let $K>L$ satisfy
$r(K)>r(L)$ and $K\delta_K>\theta$. Then
\begin{equation}\label{eq:sharp}
 \frac{b_\eta-W(0)}R
 \ge\left(1-\frac{\delta_K}{\delta_L}\right)
 \frac{\theta}{K\delta_K}-\frac{e_L}{\delta_K}.
\end{equation}
\end{lemma}

\begin{proof}
For large $N$, $r_N(K)>r_N(L)$. Hence a degree $x$ attaining
$r_N(K)$ satisfies
\[
 \ell<x\le K\log N<n,\quad a_x=Ne^{xr_N(K)}>N .
\]
Set $k=x-1$. By Lemma~\ref{lem:cycles} we can take $U=s(V^{x+1})$
in \eqref{eq:lowerp}. For the corresponding $p$ and $d$ we have
\[
 p\log N\ge d\log N\ge dx/K,\quad
 d\log(\dim U/N)=dx\;r_N(K)=dx\;r(K)+o(N)
\]
since $dx\le N$.

Choose $r(L)<t<r(K)<\beta<R<\gamma$ and set
$\xi=(\gamma-\beta)/(\gamma-t)$. For the $p$ in \eqref{eq:lowerp},
\eqref{eq:quot} gives
\[
 0<F_p(E_{\ell,k},\beta)\le P_k(\beta)F_p(C_\ell,\beta).
\]
Hence $F_p(C_\ell,\gamma)>0$ as well, since only the weights change.
By Lemma~\ref{lem:small}, $\log Q_\ell(t)=o(N)$ and
$\log P_k(\beta)=o(N)$ since $k\le\lfloor K\log N\rfloor$.
Taking logarithms in \eqref{eq:merged} and applying \eqref{eq:upper}
and \eqref{eq:marked} with Lemma~\ref{lem:tail}, we obtain
\[
 \begin{aligned}
 &\log F_p(E_{\ell,k},\beta)+(1-\xi)\theta p\log N\\
 &\quad\le (1-\beta/\gamma)\log B_{LX}(N,m)
       +(\beta/\gamma)NW(\gamma-R)+o(N).
 \end{aligned}
\]
Here $\xi t/\gamma+1-\xi=\beta/\gamma$. The error in \eqref{eq:marked}
is uniform in $p$, so $p$ may vary with $N$.

For the lower bound we use $p\log N\ge dx/K$ in the first
inequality below and $r(K)+(1-\xi)\theta/K\le R$ in the second,
since $K\delta_K>\theta$.
\[
 \begin{aligned}
 Rs_N+r(K)dx+(1-\xi)\theta p\log N
 &\ge Rs_N+\big(r(K)+(1-\xi)\theta/K\big)dx\\
 &\ge \big(r(K)+(1-\xi)\theta/K\big)(s_N+dx).
 \end{aligned}
\]
Apply \eqref{eq:lowerp} and compare the two bounds. Divide by $N$
and take the lower limit. Since $s_N+dx=N-o(N)$ and
$1-\xi=(\beta-t)/(\gamma-t)$, we obtain
\[
 \begin{aligned}
 W(0)-e_L+r(K)-\beta+\frac{\beta-t}{\gamma-t}\frac{\theta}K
 \le (1-\beta/\gamma)b_\eta+(\beta/\gamma)W(\gamma-R).
 \end{aligned}
\]
Let $\beta\downarrow r(K)$, then $\gamma\downarrow R$ and
finally $t\downarrow r(L)$. By continuity of $W$,
\[
 \frac{\delta_K}R(b_\eta-W(0))
 \ge \frac{r(K)-r(L)}{R-r(L)}\frac{\theta}K-e_L .
\]
Division by $\delta_K>0$ proves \eqref{eq:sharp}.
\end{proof}

\begin{proof}[Proof of Proposition~\ref{prop:positive}]
By Lemma~\ref{lem:unbounded} we may assume $0<D_*<\infty$.
Fix $0<\theta<D_*$ and $H>1$. Choose an increasing sequence of
integers $K_i>H$ such that $K_i\delta_{K_i}\to D_*$ and let
$L_i=\lfloor K_i/H\rfloor$. Since $\liminf_i L_i\delta_{L_i}\ge D_*$,
\begin{equation}\label{eq:ratio}
 \limsup_{i\to\infty}\frac{\delta_{K_i}}{\delta_{L_i}}
 =\limsup_{i\to\infty}\frac{L_i}{K_i}
       \frac{K_i\delta_{K_i}}{L_i\delta_{L_i}}
 \le\frac1{H} .
\end{equation}
In particular $r(K_i)>r(L_i)$ and $K_i\delta_{K_i}>\theta$
for large $i$. Moreover, Lemma~\ref{lem:convex} gives
\[
 \frac{e_{L_i}}{\delta_{K_i}}
 =\frac{K_i}{L_i}\frac{L_i e_{L_i}}{K_i\delta_{K_i}}
 \longrightarrow0 .
\]
Apply \eqref{eq:sharp} with $K=K_i$ and $L=L_i$. Taking the lower
limit in $i$ and using \eqref{eq:ratio} gives
$b_\eta\ge W(0)+R(1-1/H)\theta/D_*$. Let $H\to\infty$ and then
$\theta\uparrow D_*$.
\end{proof}

\begin{proof}[Proof of Theorem~\ref{thm:A}]
Proposition~\ref{prop:zero} gives $b\ge R+W(0)$ when $D_*=0$.
When $D_*>0$, Proposition~\ref{prop:positive} gives
$b\ge b_\eta\ge R+W(0)$. Hence by Lemmas~\ref{lem:support}
and~\ref{lem:upper},
\[
 b\le c\le R+W(0)\le b .
\]
If \eqref{eq:main} failed, then along some sequence tending to infinity
we would have $|\log B_{LX}(N)-\log B_{\Omega X}(N)|\ge\epsilon N$
for some $\epsilon>0$. Passing to a subsequence as in
Section~\ref{sec:est} would give $|b-c|\ge\epsilon$, a contradiction.
Finally, exponential growth means that the normalized logarithms have
positive lower limit and finite upper limit, so \eqref{eq:main}
proves \VP{}'s conjecture.
\end{proof}

\section{Good exponential growth}\label{sec:rate}

We characterize controlled exponential growth in terms of
cumulative dimensions. For the estimate on the eigenspaces
in \eqref{eq:power} we then show that \eqref{eq:based} forces
$D_*\ge1$ on every subsequence chosen as in Section~\ref{sec:est}.

\begin{lemma}\label{lem:controlled}
Let $U=\bigoplus_{j\ge0}U_j$ be a graded vector space of finite
type and write $U_{\le N}=\bigoplus_{j=0}^N U_j$. For $0<\alpha<\infty$,
$U$ has controlled exponential growth with $\lii U=\alpha$ if
and only if
\[
 \lim_{N\to\infty}\frac{\log\dim U_{\le N}}N=\alpha .
\]
\end{lemma}

\begin{proof}
First suppose that $\lii U=\alpha$. For every $\epsilon>0$ there
is a constant $C_\epsilon$ such that
$\dim U_{\le N}\le C_\epsilon(N+1)e^{(\alpha+\epsilon)N}$.
Together with $\dim U_N\le\dim U_{\le N}$ we get
\begin{equation}\label{eq:cumulative}
 \limsup_{N\to\infty}\frac{\log\dim U_{\le N}}N=\alpha.
\end{equation}
If $U$ has controlled exponential growth, fix $\lambda>1$ and
choose $n_i$ as in the definition. For $n_i\le N<n_{i+1}$ and
all large $i$,
\[
 \frac{\log\dim U_{\le N}}{N}
 \ge\frac{n_i}{N}\frac{\log\dim U_{n_i}}{n_i}
 \ge\frac1\lambda\frac{\log\dim U_{n_i}}{n_i}.
\]
The lower limit is at least $\alpha/\lambda$. Let $\lambda\downarrow1$.

Conversely, suppose that $N^{-1}\log\dim U_{\le N}\to\alpha>0$.
Then the dimensions $\dim U_j$ are unbounded. List in increasing
order the positive integers $n_i$ for which
\[
 \dim U_{n_i}>\max_{0\le j<n_i}\dim U_j .
\]
For $n_i\le N<n_{i+1}$ we have
\[
 \dim U_{n_i}\le\dim U_{\le N}\le (N+1)\dim U_{n_i}.
\]
Since $\log(N+1)/N\to0$, taking $N=n_i$ and $N=n_{i+1}-1$
in turn gives
\[
 \frac{\log\dim U_{n_i}}{n_i}\longrightarrow\alpha,\quad
 \frac{\log\dim U_{n_i}}{n_{i+1}-1}\longrightarrow\alpha .
\]
Since $\dim U_j\le\dim U_{\le j}$, the first limit implies
$\lii U=\alpha$. Dividing the two quotients gives
$n_{i+1}/n_i\to1$. For each $\lambda>1$ discard finitely many
terms to obtain $n_{i+1}<\lambda n_i$ for all remaining $i$.
\end{proof}

\begin{proof}[Proof of Theorem~\ref{thm:B}]
For $0<\alpha<\infty$, Theorem~\ref{thm:A} gives
\[
 \frac{\log B_{LX}(N)}N\to\alpha
 \quad\Longleftrightarrow\quad
 \frac{\log B_{\Omega X}(N)}N\to\alpha .
\]
By Lemma~\ref{lem:controlled}, the limit on the left is equivalent
to controlled exponential growth of $H_*(LX)$ with log index
$\alpha$, and the limit on the right implies
$\lii H_*(\Omega X)=\alpha$. Thus $LX$ has good exponential growth
if and only if \eqref{eq:based} holds.

Assume \eqref{eq:based} and fix $\eta>0$. Choose a subsequence
realizing the lower limit of
\[
 \frac1N\log B_{LX}\left(N,\frac{\eta N}{\log N}\right).
\]
Pass to a further subsequence as in Section~\ref{sec:est}.
To apply Proposition~\ref{prop:positive}, we show that $R\ge\alpha$
and $D_*\ge1$. For $u>R$, \eqref{eq:prod} and Lemma~\ref{lem:small}
give, at $n=\lfloor N/\log N\rfloor$,
\[
 \frac{\log B_{\Omega X}(n)}n\le u+\frac{\log P_n(u)}n=u+o(1).
\]
Since $n/N\to0$, we need $\log P_n(u)=o(n)$. The left hand side
tends to $\alpha$ by \eqref{eq:based} as $n\to\infty$. Letting
$u\downarrow R$ gives $R\ge\alpha$.

Fix $K$ with $r(K)>0$. For large $N$ choose $x\le K\log N$ attaining
$r_N(K)$. Since $N<a_x\le e^{Ax}$, we have $x>(\log N)/A$.
Thus $x\to\infty$, and \eqref{eq:based} applied at $x$ gives
\[
 r_N(K)=\frac{\log a_x-\log N}x
 \le \frac{\log B_{\Omega X}(x)}x-\frac1K
 =\alpha-\frac1K+o(1).
\]
Allowing also $r(K)=0$ gives $r(K)\le\max\{0,\alpha-1/K\}$
for every $K$. Hence
\[
 K\delta_K=K(R-r(K))\ge K(\alpha-r(K))\ge\min\{K\alpha,1\} .
\]
Thus $D_*\ge1$. By Proposition~\ref{prop:positive} the chosen
lower limit is at least $R+W(0)\ge\alpha$. For the reverse bound
use $B_{LX}(N,\eta N/\log N)\le B_{LX}(N)$ and Theorem~\ref{thm:A}.
\end{proof}

\section{Applications and examples}\label{sec:appl}

We use the ranks of the rational homotopy groups to prove
Corollaries~\ref{cor:finite} and~\ref{cor:cof}.
Examples~\ref{ex:osc} and~\ref{ex:ranks} distinguish exponential
growth, good exponential growth and the condition on the ranks.

\subsection{Rational homotopy groups and finite complexes}
Recall that $a_i=\dim(sV)^i=\dim(\pi_{i+1}(X)\otimes\Q)$ for $i\ge1$.
When $0<\lii sV<\infty$, shifting degrees by one does not change the
log index. Hence \cite[(4)]{FHT13} and \eqref{eq:cumulative} give
\begin{equation}\label{eq:rankupper}
 \limsup_{N\to\infty}\frac{\log B_{\Omega X}(N)}N
 =\lii H_*(\Omega X)=\lii sV.
\end{equation}

\begin{proposition}\label{prop:ranks}
Suppose that
\begin{equation}\label{eq:ranks}
 0<\alpha=\lim_{N\to\infty}\frac1N\log\left(\sum_{i=1}^N a_i\right)
 <\infty .
\end{equation}
Then \eqref{eq:based} holds with the same $\alpha$. In particular
$LX$ has good exponential growth and \eqref{eq:power} holds.
\end{proposition}

\begin{proof}
By Lemma~\ref{lem:controlled} applied to $sV$, \eqref{eq:ranks}
implies $\lii sV=\alpha$. The inclusion $sV\subset\Lambda sV$
gives $\sum_{i=1}^N a_i\le B_{\Omega X}(N)$, so the lower limit
in \eqref{eq:based} is at least $\alpha$. The upper limit equals
$\alpha$ by \eqref{eq:rankupper}. Now apply Theorem~\ref{thm:B}.
\end{proof}

\begin{proof}[Proof of Corollary~\ref{cor:finite}]
Let $n=\dim X$ and $\alpha_X=\lii(\pi_*(X)\otimes\Q)$.
Since $X$ is rationally hyperbolic, \cite[Theorem~1]{FHT09}
gives $0<\alpha_X<\infty$ and
\[
 \sum_{j=r+2}^{r+n}\dim(\pi_j(X)\otimes\Q)
 =\exp(\alpha_X r+o(r)).
\]
Taking $r=N+1-n$, we obtain
\[
 \exp(\alpha_X N+o(N))=\sum_{i=N+2-n}^{N}a_i
 \le\sum_{i=1}^{N}a_i .
\]
By \eqref{eq:cumulative} applied to $sV$, the upper limit in
\eqref{eq:ranks} is $\alpha_X$. Thus \eqref{eq:ranks} holds with
$\alpha=\alpha_X$. Now apply Proposition~\ref{prop:ranks} and
\eqref{eq:rankupper}.
\end{proof}

If $X$ is rationally elliptic and finite, $\dim V<\infty$.
Since the exponents in any monomial through degree $N$ are at
most $N$, both $B_{LX}(N)$ and $B_{\Omega X}(N)$ are bounded
above by $(N+1)^{2\dim V}$.

\begin{remark}
Let $X$ be a simply connected space of CW homotopy type with
rational homology of finite type and finite rational
Lusternik--Schnirelmann category. Suppose that the rational Betti
numbers of $X$ grow at most exponentially and $a_i>0$ for infinitely
many $i$. Then the conclusions of Corollary~\ref{cor:finite} still
hold. Indeed, \cite[Theorem~4]{FHT09} gives
$0<\alpha_X=\lii(\pi_*(X)\otimes\Q)<\infty$ and, for some fixed $d$,
\[
 \sum_{i=N-d}^{N}a_i=\exp(\alpha_X N+o(N)).
\]
As in the proof of Corollary~\ref{cor:finite}, \eqref{eq:ranks}
follows with $\alpha=\alpha_X$.
\end{remark}

\begin{proof}[Proof of Corollary~\ref{cor:cof}]
Inertness gives a rational right homotopy inverse of $\Omega h$
by the discussion preceding \cite[Theorem~2.5]{HT}. By
\cite[Theorem~2.3 and (2.1)]{HT} we have a rational homotopy equivalence
\[
 \Omega Y\simeq_{\Q}\Omega Z\times\Omega\big((\Omega Z\wedge\Sigma A)
                                           \vee\Sigma A\big).
\]
Since neither $\Sigma A$ nor $Z$ is rationally contractible,
\cite[Lemma~2.4]{HT} and the splitting give
\[
 \lii H_*(\Omega Y)\ge
 \lii H_*\big(\Omega((\Omega Z\wedge\Sigma A)\vee\Sigma A)\big)>0 .
\]
The polynomial bound for rationally elliptic finite complexes
therefore implies that $Y$ is rationally hyperbolic. Apply
Corollary~\ref{cor:finite}.
\end{proof}

\subsection{Two examples}
Fix $\alpha>0$. For a strictly increasing sequence of integers
$d_r\ge2$, take a CW approximation $X$ to the product
\[
 \prod_{r\ge1}K(\Q^{a_{d_r}},d_r+1),\quad
 a_{d_r}=\lceil e^{\alpha d_r}\rceil .
\]
Thus $a_i=0$ for $i\notin\{d_1,d_2,\ldots\}$. The connectivity
of the omitted factors tends to infinity. Hence projection onto a
sufficiently large finite subproduct induces an isomorphism in
any fixed range of cohomological degrees. In particular $X$ has
rational homology of finite type. The generators of
$H^*(\Omega X)\cong\Lambda sV$ occur precisely in degrees $d_r$.
Since $\lii sV=\alpha$, \eqref{eq:rankupper} and Theorem~\ref{thm:A}
give
\[
 \limsup_{N\to\infty}\frac{\log B_{LX}(N)}N
 =\limsup_{N\to\infty}\frac{\log B_{\Omega X}(N)}N=\alpha .
\]

\begin{example}\label{ex:osc}
Fix $0<\lambda<\alpha$ and take
$d_{r+1}=\lceil e^{\lambda d_r}\rceil$, starting with $d_1$
large enough that $d_{r+1}>d_r$ for all $r$. We claim that
\[
 \liminf_{N\to\infty}\frac{\log B_{LX}(N)}N
 =\liminf_{N\to\infty}\frac{\log B_{\Omega X}(N)}N
 =\alpha-\lambda .
\]
For the lower bound we use only that $d_{r-1}/d_r\to0$ and
$d_{r+1}\le\lceil e^{\lambda d_r}\rceil$ for all large $r$.
For $d_r\le N<d_{r+1}$ and $r$ sufficiently large, let
\[
 m=\lfloor N/d_r\rfloor,\quad
 t=\lfloor(N-md_r)/d_{r-1}\rfloor .
\]
Then $0\le N-md_r-td_{r-1}<d_{r-1}$. Since $md_r\le d_{r+1}-1$
and $td_{r-1}\le d_r-1$, we have $m<e^{\lambda d_r}$ and
$t<e^{\lambda d_{r-1}}$.

Choose $m$ distinct basis elements of $(sV)^{d_r}$ and $t$ of
$(sV)^{d_{r-1}}$. The products are distinct basis monomials,
even when one or both degrees are odd. By \eqref{eq:choose},
using the empty product if $t=0$, we obtain
\[
 \begin{aligned}
 \log B_{\Omega X}(N)
 &\ge \log\binom{a_{d_r}}m+\log\binom{a_{d_{r-1}}}t\\
 &\ge(\alpha-\lambda)(md_r+td_{r-1})
 \ge(\alpha-\lambda)(N-d_{r-1}).
 \end{aligned}
\]
Since $d_{r-1}/N\le d_{r-1}/d_r\to0$, the lower limit is at least
$\alpha-\lambda$.

For the reverse inequality take $N=d_{r+1}-1$. Since
$P_N(u)=P_{d_r}(u)$, for $\alpha-\lambda<u<\alpha$ we obtain
from \eqref{eq:prod}
\[
 \log B_{\Omega X}(N)\le uN+\log P_{d_r}(u)
 \le uN+O_u(e^{(\alpha-u)d_r})=uN+o(N).
\]
Indeed, $\sum_{i=1}^{d_r}e^{(\alpha-u)i}=O_u(e^{(\alpha-u)d_r})$
and $\alpha-u<\lambda$. Letting $r\to\infty$ and then
$u\downarrow\alpha-\lambda$ gives the reverse inequality for
$\Omega X$. Theorem~\ref{thm:A} gives the same lower limit for $LX$.
Thus the Betti numbers of both loop spaces grow exponentially.
Since the lower and upper limits differ, Lemma~\ref{lem:controlled}
rules out controlled exponential growth for both.
\end{example}

\begin{example}\label{ex:ranks}
Take $d_{r+1}=d_r^2$. The upper limit in \eqref{eq:ranks} is
$\alpha$ by \eqref{eq:cumulative}, but at $N=d_{r+1}-1$,
\[
 0\le\frac1N\log\left(\sum_{i=1}^N a_i\right)
 \le\frac{\log(r\lceil e^{\alpha d_r}\rceil)}{d_r^2-1}
 \longrightarrow0 .
\]
On the other hand, $d_{r-1}/d_r\to0$ and for every $0<\lambda<\alpha$
we have $d_{r+1}=d_r^2\le\lceil e^{\lambda d_r}\rceil$ for all large $r$.
The lower bound in Example~\ref{ex:osc} gives
\[
 \liminf_{N\to\infty}\frac{\log B_{\Omega X}(N)}N\ge\alpha-\lambda .
\]
Letting $\lambda\downarrow0$ gives \eqref{eq:based} since the upper
limit equals $\alpha$. Thus $LX$ has good exponential growth by
Theorem~\ref{thm:B}, even though the limit in \eqref{eq:ranks}
fails to exist.
\end{example}

\raggedbottom

\end{document}